\documentclass[11pt,letter paper,twoside,final]{article}
\usepackage[english]{babel}
\usepackage{amsfonts}
\usepackage[utf8]{inputenc}
\usepackage{amssymb,amsmath,amsthm}
\usepackage{enumitem}
\usepackage[pdftex]{graphicx}
\usepackage{csquotes}

\PassOptionsToPackage{dvipsnames,table}{xcolor}
\usepackage{tikz}

\usepackage{float}
\usepackage{verbatim}
\usepackage{booktabs}
\usepackage{array}
\newcolumntype{C}[1]{>{\centering\arraybackslash}m{#1}}
\usepackage{adjustbox}
\usepackage[backref=true, maxcitenames=3, maxbibnames=100, backend=biber]{biblatex}  
\usepackage[pdftex]{hyperref}
\usepackage[inner=2.8cm, outer= 2.8cm, top=2.8cm, bottom=2.8cm]{geometry}

\hypersetup{colorlinks, citecolor=black, filecolor=black, linkcolor=black, urlcolor=black}

\newcommand{\blfootnote}[1]{%
  \begingroup
  \renewcommand{\thefootnote}{}%
  \footnotetext{#1}%
  \endgroup
}

\AtEveryBibitem{%
  \clearfield{url}%
  \clearfield{urldate}%
  \clearfield{doi}%
  \clearfield{isbn}%
  \clearfield{issn}%
  \clearfield{note}%
  \clearfield{mrnumber}%
  \clearfield{mrclass}%
  \clearfield{mrreviewer}%
  \clearlist{location}%
}
\DeclareFieldFormat[article,inproceedings,incollection]{title}{#1}
\DeclareDelimFormat[bib]{finalnamedelim}{%
  \addspace\bibstring{and}\space}
\DeclareFieldFormat{doi}{%
  \href{https://doi.org/#1}{https://doi.org/#1}}
\renewbibmacro{in:}{%
  \ifentrytype{article}{}{%
    \printtext{\bibstring{in}\intitlepunct}}}

\hypersetup{colorlinks, citecolor=black, filecolor=black, linkcolor=black, urlcolor=black, pdftex}
\newcolumntype{C}[1]{>{\centering\arraybackslash}m{#1}}
\theoremstyle{definition}

\theoremstyle{definition}
\newtheorem{theorem}{Theorem}[section]
\newtheorem{lemma}[theorem]{Lemma}
\newtheorem{corollary}[theorem]{Corollary}

\newtheorem{proposition}[theorem]{Proposition}
\newtheorem{problem}[theorem]{Problem}
\newtheorem{question}[theorem]{Question}

\newcommand{\Cay}{\mathrm{Cay}}

\newcommand{\Aut}{\mathrm{Aut}}
\newcommand{\Sym}{\mathrm{Sym}}

\newcommand{\beg}{\mathrm{beg}}
\newcommand{\inv}{\mathrm{inv}}
\newcommand{\sgn}{\mathrm{sgn}}

\def \ZZ {\mathbb {Z}}

\newcommand{\modulo}[3]{#1 \equiv #2 \: (\textrm{mod }#3)}

\begin{document}

\begin{center}
\Large{\textbf{Quasi-semiregular automorphisms of tetravalent vertex-transitive graphs and an application to self-reverse distance magic labelings}} \\ [+4ex]
Ksenija Rozman{\small$^{a,b,*}$}, Primo\v z \v Sparl{\small$^{a, c, d}$} \\ [+2ex]
{\it \small
$^a$Institute of Mathematics, Physics and Mechanics, Ljubljana, Slovenia\\
$^b$University of Primorska, FAMNIT, Koper, Slovenia\\
$^c$University of Ljubljana, Faculty of Education, Ljubljana, Slovenia\\
$^d$University of Primorska, Institute Andrej Maru\v si\v c, Koper, Slovenia\\
}
\end{center}

\blfootnote{

Email addresses:
ksenija.rozman@pef.uni-lj.si (Ksenija Rozman),
primoz.sparl@pef.uni-lj.si (Primo\v z \v Sparl)

* - corresponding author at: Institute of Mathematics, Physics and Mechanics, Ljubljana, Slovenia
}

\hrule

\begin{abstract}

The results of this paper bring together two topics from graph theory which, at first sight, seem rather unrelated. On the one hand, we continue the investigation of tetravalent arc-transitive graphs admitting quasi-semiregular automorphisms, initiated by Feng et al. and completed by Yin and Feng, who proved that every connected tetravalent arc-transitive graph admitting a quasi-semiregular automorphism is a Cayley graph of an abelian group of odd order. We show that the same conclusion is valid under the weaker assumption of vertex-transitivity. 

On the other hand, we investigate distance magic labelings of tetravalent vertex-transitive graphs. A distance magic labeling of a regular graph of order \(n\) is a bijection from its vertex set to \(\{1-n,3-n,\ldots,n-1\}\) such that the sum of the labels of the neighbors of each vertex is zero. Such a labeling is called self-reverse if the permutation swapping vertices with opposite labels is an automorphism of the graph. For a regular graph of odd order this automorphism is a quasi-semiregular involution. We prove that all connected tetravalent Cayley graphs of abelian groups of odd order are nonsingular and hence cannot be distance magic. Together with the above characterization result concerning quasi-semiregular automorphisms, this yields a nonexistence theorem for self-reverse distance magic labelings of connected tetravalent vertex-transitive graphs of odd order. 
\end{abstract}

\hrule

\begin{quotation}

\noindent {\em \small Keywords: quasi-semiregular, tetravalent, singularity, vertex-transitive, self-reverse distance magic labeling} \\
{\small Mathematics Subject Classification: 20B25, 05C78}

\end{quotation}

\section{Introduction} \label{sec:introduction}

Throughout the paper, all graphs are finite, simple (except in the case of quotients in Subsection~\ref{subsec:non-solvable}) and connected, and all
groups are finite. For a graph \(\Gamma\), we denote its vertex set, edge set and automorphism group by \(V(\Gamma)\), \(E(\Gamma)\) and \(\Aut(\Gamma)\), respectively. An \emph{arc} of \(\Gamma\) is an ordered pair of adjacent vertices. For \(G\leq \Aut(\Gamma)\), \(\Gamma\) is said to be \emph{\(G\)-vertex-transitive}, \emph{\(G\)-edge-transitive} or \emph{\(G\)-arc-transitive} if \(G\) is transitive on the vertices, edges or arcs of~\(\Gamma\), respectively. We simply say that \(\Gamma\) is \emph{vertex-transitive}, \emph{edge-transitive} or \emph{arc-transitive} if it is \(\Aut(\Gamma)\)-vertex-transitive, \(\Aut(\Gamma)\)-edge-transitive or \(\Aut(\Gamma)\)-arc-transitive, respectively.

Let \(G\) be a group and let \(S\subseteq G\setminus\{1\}\) be a set such that \(S=S^{-1}\). The \emph{Cayley graph} \(\Cay(G;S)\) has vertex set \(G\) and two vertices \(g,h\in G\) are adjacent whenever \(h=sg\) for some \(s\in S\). We say that \(\Cay(G;S)\) is \emph{normal} if the right regular representation of~\(G\) is normal in~\(\Aut(\Gamma)\) (see~\cite{Xu98}).

Let \(G\) be a permutation group on a set~\(\Omega\). For \(\alpha\in\Omega\), we denote by~\(G_\alpha\) the stabilizer of~\(\alpha\) in~\(G\). The action of~\(G\) on~\(\Omega\) is \emph{semiregular} if \(G_\alpha=1\) for all \(\alpha\in\Omega\). A nonidentity permutation~\(g\) of~\(\Omega\) is called \emph{semiregular} if the cyclic group \(\langle g\rangle\) is semiregular. Equivalently, all cycles of~\(g\) on~\(\Omega\) have the same length.

A permutation group \(G\) on~\(\Omega\) is said to act \emph{quasi-semiregularly} if it fixes a unique point \(\alpha\in\Omega\) and acts semiregularly on \(\Omega\setminus\{\alpha\}\). A permutation~\(g\) of~\(\Omega\) is called \emph{quasi-semiregular} if \(\langle g\rangle\) acts quasi-semiregularly. In particular, a quasi-semiregular permutation has a unique fixed point and all its remaining cycles have the same length.
\\

Semiregular automorphisms play an important role in the study of vertex-transitive graphs. This is evident by an enormous amount of work regarding a famous question in algebraic graph theory from 1981~\cite{Marusic81} asking about the existence of a semiregular automorphism in finite vertex-transitive graphs. This question, together with the more general Polycirculant Conjecture, gave rise to a lot of research and has been answered in the affirmative for a number of important classes of vertex-transitive graphs, see~\cite{AAS19,BGS25,DMMN07b,Marusic17} and the references therein. Very recently, the general conjecture was disproved in~\cite{FL26}, where the authors constructed an infinite family of counterexamples. Nevertheless, the conjecture holds for tetravalent vertex-transitive graphs~\cite{DMMN07b}, which are the main topic of this paper.

A natural one fixed point analogue of a semiregular automorphism is a \emph{quasi-semiregular automorphism}. In a sense, a quasi-semiregular automorphism can be viewed as being as close as possible to a semiregular one while still possessing a fixed point. Quasi-semiregular group actions appeared in the study of quasi \(m\)-Cayley graphs introduced in~\cite{KMMM13}. In recent years, quasi-semiregular elements have also been investigated from the perspective of finite permutation groups~\cite{GMP26}. In contrast to semiregular automorphisms, whose existence is guaranteed in all tetravalent vertex-transitive graphs, the existence of quasi-semiregular automorphisms in tetravalent vertex-transitive graphs is considerably more restrictive. As we show in the present paper it imposes strong restrictions on the structure of such graphs.

Quasi-semiregular automorphisms in highly symmetric graphs of small valence were investigated  in~\cite{FHKKM19}. Among other results, the authors characterized connected tetravalent \(G\)-arc-transitive graphs for a solvable group~\(G\) containing a quasi-semiregular automorphism. The remaining case where~\(G\) is non-solvable was subsequently resolved in~\cite{YF21}, where the authors proved that every connected tetravalent arc-transitive graph admitting a quasi-semiregular automorphism is a Cayley graph of an abelian group of odd order (we mention that this line of investigation was later extended to arc-transitive graphs of prime valence~\cite{YFZJ23}).

The first aim of the present paper is to continue this line of investigation by weakening arc-transitivity to vertex-transitivity. At first sight, one might expect that the situation will become less rigid, since without arc-transitivity one generally has less control over vertex stabilizers and their local actions. Nevertheless, we show that the strong structural conclusion obtained for connected tetravalent arc-transitive graphs remains. More precisely, using similar ideas as in~\cite{FHKKM19} and~\cite{YF21} we prove the following result.

\begin{theorem}\label{th:main}
Let \(\Gamma\) be a connected tetravalent vertex-transitive graph admitting a quasi-semiregular automorphism. Then \(\Gamma\) is a Cayley graph of an abelian group of odd order.
\end{theorem}

Our interest in quasi-semiregular automorphisms was mostly motivated by a seemingly completely different topic, namely by distance magic labelings of graphs. 
A graph of order \(n\) is \emph{distance magic} if its vertices can be labeled bijectively by the integers from~\(1\) to~\(n\) so that the sum of the labels of the neighbors of a vertex is a constant. For regular graphs it turns out that one can use the labels \(1-n,3-n,\ldots,n-1,\) in which case the sum of the labels of the neighbors of a vertex is zero (for precise definitions see Section~\ref{sec:DM}). 

The classification or at least a characterization of tetravalent distance magic graphs is a long-term project initiated by Rao~\cite{Rao08} in 2008. Despite a number of partial results obtained since then (see for instance \cite{ACPT15,CF16,KFK12,MS21,Rozman26,RS24} and the references therein), a complete classification remains open. It is therefore natural to investigate more structured subclasses of tetravalent graphs. One such direction is the classification of tetravalent distance magic Cayley graphs. This is particularly relevant since many of the known infinite families of tetravalent distance magic graphs are Cayley graphs (see the discussion in~\cite{KRS26}). The present paper contributes to this line of research by proving that there exists no tetravalent distance magic Cayley graph of an abelian group of odd order (see Proposition~\ref{prop:CayleyAbelian}). 
Moreover, we prove that every connected vertex-transitive graph of prime-power order whose valence is coprime to its order is nonsingular (see Proposition~\ref{prop:prime}). In particular, there exists no vertex-transitive distance magic graph (regardless of the valence) of prime order.

We now describe a direct connection between distance magic labelings of graphs and the quasi-semiregular automorphisms studied in the present paper. Recently, the authors of~\cite{KRS26} introduced the notion of a \emph{self-reverse} distance magic labeling of a graph. Perhaps stating this somewhat vaguely (see Section~\ref{sec:applications} for a precise definition), a distance magic labeling is \emph{self-reverse} if the involutory permutation which maps each vertex to the vertex carrying the opposite label is an automorphism of the graph. Thus, the symmetry of the labeling is in fact an actual symmetry of the graph. 
The nature of this involutory automorphism depends on the parity of the order of the graph. If the order is even, the vertices are paired according to opposite labels. Hence this involution is semiregular, with all its orbits of size two. If the order is odd, there is a unique vertex labeled zero (in the above mentioned alternative way of labeling for regular graphs), which is therefore the unique fixed vertex of the reversing involution, while all remaining vertices are again paired according to opposite labels. Consequently, this involution is quasi-semiregular. This provides a direct link between self-reverse distance magic labelings of graphs of odd order and the quasi-semiregular automorphisms considered above. This connection allows us to apply Theorem~\ref{th:main} to self-reverse distance magic labelings, yielding the following result.

\begin{corollary}
\label{cor:self-reverse}
Let \(\Gamma\) be a connected tetravalent vertex-transitive graph of odd order. Then \(\Gamma\) admits no self-reverse distance magic labeling.
\end{corollary}

We postpone a more detailed discussion of the significance of
Corollary~\ref{cor:self-reverse} for tetravalent distance magic graphs to Section~\ref{sec:applications}. There we relate the result to several open questions from~\cite{KRS26} concerning self-reverse distance magic labelings and explain how it affects the search for a possible tetravalent vertex-transitive distance magic graph of odd order.
\\

The paper is organized as follows. In Section~\ref{sec:qsr} we study connected tetravalent vertex-transitive graphs admitting a quasi-semiregular automorphism. We start with a collection of preliminary results about quasi-semiregular automorphisms of tetravalent vertex-transitive graphs and then prove Theorem~\ref{th:main}. Section~\ref{sec:DM} is devoted to distance magic graphs. After introducing the necessary terminology and recalling some basic facts, we obtain a sufficient condition for nonsingularity of vertex-transitive graphs of prime-power order (Proposition~\ref{prop:prime}) and we show that there exists no tetravalent distance magic Cayley graph of an abelian group of odd order (Proposition~\ref{prop:CayleyAbelian}). Finally, in Section~\ref{sec:applications}, we apply the results from Sections~\ref{sec:qsr} and~\ref{sec:DM} to self-reverse distance magic labelings. We derive Corollary~\ref{cor:self-reverse} and discuss its consequences for Questions~7.1, 7.3 and~7.4 from~\cite{KRS26}.

\section{Quasi-semiregular automorphisms} \label{sec:qsr}

In this section we study connected tetravalent vertex-transitive graphs admitting a quasi-semire\-gular automorphism and prove Theorem~\ref{th:main}. We begin with two basic observations concerning the order of a quasi-semiregular automorphism and the action of the corresponding full automorphism group on the edges. Although the arguments are standard in algebraic graph theory, we include the details in order to keep the paper self-contained.

\begin{lemma}\label{lemma:inv}
Let \(\Gamma\) be a connected tetravalent vertex-transitive graph admitting a quasi-semiregular automorphism. Then \(\Gamma\) is of odd order and every quasi-semiregular automorphism of \(\Gamma\) has order~\(2\) or~\(4\). Consequently, each subgroup \(G \le \Aut(\Gamma)\) containing a quasi-semiregular automorphism in fact contains a quasi-semiregular involution.
\end{lemma}

\begin{proof}
Let \(g \in \Aut(\Gamma)\) be quasi-semiregular and let \(v\) be its unique fixed vertex. Since \(|\Gamma(v)|=4\) and \(g\) is semiregular on~\(\Gamma(v)\), it follows that \(|g|\) divides~\(4\). If \(|g|=2\), then \(g\) is a quasi-semiregular involution while if \(|g|=4\), then \(g^2\) is a quasi-semiregular involution. Since the orbits of such an involution on \(V(\Gamma)\setminus\{v\}\) all have length~\(2\), \(|V(\Gamma)|\) is odd. 
\end{proof}

\begin{lemma} \label{lemma:aut}
Let \(\Gamma\) be a connected tetravalent vertex-transitive graph and let \(G\leq\Aut(\Gamma)\) act transitively on \(V(\Gamma)\) and contain a quasi-semiregular automorphism. Then either \(\Gamma\) is \(G\)-arc-transitive, or \(G\) has exactly two orbits on \(E(\Gamma)\). In the latter case, the stabilizer of a vertex in~\(G\) is a non-trivial \(2\)-group.
\end{lemma}

\begin{proof}
By Lemma~\ref{lemma:inv}, \(G\) contains a quasi-semiregular involution. Denote one of them by~\(t\) and let \(v\) be the unique vertex fixed by \(t\). Since \(t\) fixes no vertex in \(\Gamma(v)\), its induced action on the four neighbors of \(v\) is a product of two disjoint transpositions.
Suppose that \(\Gamma\) is not \(G\)-arc-transitive. Since \(G_v\) is not transitive on \(\Gamma(v)\) and \(\langle t\rangle \le G_v\), the \(G_v\)-orbits on \(\Gamma(v)\) are precisely the \(\langle t\rangle\)-orbits on \(\Gamma(v)\).
In particular, \(G\) has exactly two orbits on the arcs of \(\Gamma\).

Suppose first that \(\Gamma\) is \(G\)-edge-transitive. In this case \(\Gamma\) is \(G\)-half-arc-transitive. Choose one of the two \(G\)-orbits on arcs and orient every edge accordingly. With respect to this orientation, every vertex has out-valence \(2\) and in-valence \(2\).
Since \(t\) preserves each \(G\)-orbit on arcs, it interchanges the two out-neighbors of \(v\), and also the two in-neighbors of \(v\). Consider the alternating cycle (that is, the cycle on which every two consecutive edges have opposite orientation) \(C\) containing the two edges directed out of \(v\). Such a cycle is uniquely determined by these two edges. Hence~\(t\) preserves~\(C\). More precisely, the restriction of the action of~\(t\) to~\(C\) is the reflection of the cycle \(C\) with respect to~\(v\). But, since \(C\) has even length (see for instance~\cite{Marusic98}), the vertex antipodal to \(v\) on~\(C\) is fixed by~\(t\). This contradicts the fact that \(v\) is the unique fixed vertex of \(t\).

Consequently, \(G\) is not edge-transitive. Since \(G\) has two orbits on arcs, it also has two orbits on edges. Finally, since \(G\) is vertex-transitive, the permutation group induced by the action of~\(G_u\) on \(\Gamma(u)\) is a subgroup of \(\mathbb Z_2\times\mathbb Z_2\) for every \(u \in V(\Gamma)\). By connectedness, \(G_v\) is a \(2\)-group.

\end{proof}

The second possibility in Lemma~\ref{lemma:aut} leads naturally to the notion of half-edge-transitivity, introduced already in~\cite{WF12}. 
Let \(G\leq\Aut(\Gamma)\) act transitively on \(V(\Gamma)\). We say that \(\Gamma\) is \emph{\(G\)-half-edge-transitive} if \(G\) has exactly two orbits on the arc set of \(\Gamma\) and exactly two orbits on the edge set of \(\Gamma\). If \(G=\Aut(\Gamma)\), then \(\Gamma\) is simply called \emph{half-edge-transitive}. This should not be confused with half-arc-transitivity. A \(G\)-half-arc-transitive graph is \(G\)-vertex-transitive and \(G\)-edge-transitive, but not \(G\)-arc-transitive. 
Consequently, Lemma~\ref{lemma:aut} shows that if a tetravalent graph~\(\Gamma\) admits a quasi-semiregular automorphism and is not arc-transitive, then \(\Gamma\) is half-edge-transitive.

We will also use the following simple but useful observation concerning the centralizer of a quasi-semiregular subgroup (a proof can be found in~\cite{FHKKM19}).

\begin{lemma} \cite[Lemma~2.4]{FHKKM19} \label{lemma:centralizer}
Let \(\Gamma\) be a \(G\)-vertex-transitive graph for some \(G \le \Aut(\Gamma)\) and let \(H \le G\) be a non-trivial subgroup which is quasi-semiregular on~\(V(\Gamma)\) with the fixed vertex~\(v\). Then \(C_G(H) \le G_v\).
\end{lemma}

The distinction between the solvable and non-solvable cases, used in the study of tetravalent arc-transitive graphs with a quasi-semiregular automorphism in~\cite{FHKKM19,YF21}, turns out to be useful for tetravalent vertex-transitive graphs as well. We therefore consider the two cases separately, starting with the solvable case. Moreover, the main idea of the proof is similar to that in~\cite{FHKKM19,YF21}.

\subsection{Solvable case} \label{subsec:solvable}

Before stating Proposition~\ref{prop:solvable}, we clarify the choice of the whole group of automorphisms instead of its subgroup as the group assumed to be solvable. Namely, the proof of Proposition~\(\ref{prop:solvable}\) only requires a solvable subgroup \(A\le\Aut(\Gamma)\) such that \(\Gamma\) is \(A\)-half-edge-transitive and \(A\) contains a quasi-semiregular automorphism. However, Proposition 2.8 will show that for a connected tetravalent half-edge-transitive graph admitting a quasi-semiregular automorphism, the full automorphism group is necessarily solvable. Thus, in the solvable case we gain no additional examples by using a seemingly weaker assumption.

\begin{proposition}\label{prop:solvable}
Let \(\Gamma\) be a connected tetravalent half-edge-transitive graph admitting a quasi-semiregular automorphism. If \(\Aut(\Gamma)\) is solvable, then \(\Gamma\) is a normal Cayley graph of an abelian group of odd order.
\end{proposition}

\begin{proof}

By Lemma~\ref{lemma:inv}, \(\Gamma\) is of odd order and \(\Aut(\Gamma)\) contains a quasi-semiregular involution \(t\). Let \(v\) be its unique fixed vertex. Set \(A = \Aut(\Gamma)\) and define \(G=\langle t^A \rangle = \langle \{t^a \colon a \in A \} \rangle\) to be the normal closure of \(t\). Clearly, \(G \lhd A\). 

All \(G\)-orbits on \(V(\Gamma)\) are of the same size which is odd since \(|V(\Gamma)|\) is odd. Let \(B\) be one of these orbits. Since \(B^t=B\), the quasi-semiregular involution \(t\) has a fixed point in~\(B\), implying that \(v \in B\). But then \(B\) is  the only \(G\)-orbit on \(V(\Gamma)\). Therefore, \(G\) is vertex-transitive. 

Let \(F(G)\) be the Fitting subgroup of \(G\), that is, the largest normal nilpotent subgroup of~\(G\). Since \(F(G)\) is nilpotent, it can be expressed as a direct product of its Sylow subgroups. Let \(P\) be the Sylow \(2\)-subgroup of \(F(G)\). Because Sylow subgroups are characteristic in \(F(G)\) we have that \(P \lhd G \). Consider the corresponding action of \(P\) on \(V(\Gamma)\). Since \(P\) is a \(2\)-group and it is normal in~\(G\), all \(P\)-orbits are of the same size \(2^k\) for some integer~\(k\). But since \(|V(\Gamma)|\) is odd, this forces \(k=0\). Thus, \(P=1\) and consequently, \(F(G)\) has odd order. Note that Lemma~\ref{lemma:aut} then ensures that \(F(G)\) is semiregular on \(V(\Gamma)\).

We now prove that \(F(G)\) is abelian (but see also~\cite[Exercise 54]{Rose94}). Consider the action of \(\langle t \rangle\) on \(F(G)\) by conjugation. By Lemma~\ref{lemma:centralizer}, \(C_{G}(\langle t \rangle) \le G_v \). Moreover, since \(F(G)\) has odd order, Lemma~\ref{lemma:aut} implies that \(G_v \cap F(G)=1\). Therefore, \( C_{F(G)}(\langle t \rangle) = C_{G}(\langle t \rangle) \cap F(G) \le G_v \cap F(G)=1\). It follows that \(1 \in F(G)\) is the only element of~\(F(G)\) fixed by~\(t\) in the above mentioned action of~\(\langle t \rangle\) on~\(F(G)\). The mapping on~\(F(G)\), defined by \(f \mapsto f^tf^{-1}\), is thus one to one and since \(F(G)\) is finite, it is also onto. Consequently, each element \( g \in F(G)\) can be written as \(g=f^tf^{-1}\) for some \(f \in F(G)\). It follows that \(g^t=(f^tf^{-1})^t=f(f^t)^{-1}=(f^tf^{-1})^{-1} = g^{-1}\), so \(t\) acts on \(F(G)\) by inversion. Moreover, for every \(f_1,f_2\in F(G)\) we have
\[
f_1^{-1}f_2^{-1} =
f_1^t f_2^t =
(f_1f_2)^t =
(f_1f_2)^{-1} =
f_2^{-1}f_1^{-1}.
\]
Thus, \(f_1f_2=f_2f_1\), and so \(F(G)\) is abelian.

We next prove that \(F(G)\) is regular. Consider the action of \(G\) on \(F(G)\) by conjugation. Its kernel is \(C_G(F(G))\). Since \(G\) is solvable, we have \(C_G(F(G))\le F(G)\) by~\cite[Theorem 7.67]{Rose94}. 
As \(F(G)\) is abelian, it follows that \(C_G(F(G))=F(G)\). The kernel of the above action of~\(G\) on~\(F(G)\) is thus equal to \(F(G)\), and consequently conjugation induces an embedding \(\varphi \colon G/F(G) \rightarrow \Aut(F(G))\). We have already established that \(t\) acts on \(F(G)\) by inversion. We claim that every conjugate~\(t^a\), where \(a \in A\), induces the same automorphism of \(F(G)\). Indeed, since \(F(G)\) is characteristic in \(G\) and \(G \lhd A\), we have that \(F(G) \lhd A\). For every \(a \in A\) and \(g \in F(G)\) we thus have that \(g^{a^{-1}} \in F(G)\), and so
\[
g^{a^{-1}ta}=\bigl(g^{a^{-1}}\bigr)^{ta}=\bigl((g^{a^{-1}})^{-1}\bigr)^a=g^{-1}.
\]
Therefore, \(\varphi\bigl(t^aF(G)\bigr) = \varphi\bigl(tF(G)\bigr)\) for every \(a\in A\). Since \(\varphi\) is one to one, it follows that for all \(a\in A\), the conjugates \(t^a\) lie in the coset \(tF(G)\).  As \(G=\langle t^A\rangle\), it follows that \( G/F(G) = \langle tF(G)\rangle \). Since \(t\notin F(G)\) and \(t^2=1\), we have \([G:F(G)]=2.\) Moreover, as \(|F(G)|\) is odd and \(G_v\) is a non-trivial \(2\)-group, it follows that \(|G_v| = 2.\) Since \(G\) is vertex-transitive, \[|F(G)| = |G| / 2 = |V(\Gamma)|\,|G_v| / 2 = |V(\Gamma)|.\] The fact that \(F(G)\) is semiregular on \(V(\Gamma)\) thus implies that it is in fact regular. Therefore,  \(\Gamma\) is a normal Cayley graph of the abelian group \(F(G)\) of odd order (recall that \(F(G) \lhd A\)).

\end{proof}

\paragraph{Remark.}
We point out that solvability of \(G\) is used only to prove that \(F(G)\) is regular. More precisely, it allows us to use the well-known property \(C_G(F(G))\leq F(G)\) of the Fitting subgroup of a solvable group to show that it is regular. This argument does not extend directly to the non-solvable case. For a non-solvable group, the Fitting subgroup need not be self-centralizing and may even be trivial. In fact, Proposition~\ref{prop:nonsolvable} will show that the non-solvable case cannot occur.

\subsection{Non-solvable case} \label{subsec:non-solvable}

Although all graphs considered in this paper are simple, their quotients need not be. We therefore distinguish between the usual simple quotient and the quotient where we allow loops, parallel links and semiedges (see for example, \cite[Section~2]{KMP18} or \cite{MNS00}). To make things precise, we provide the corresponding definitions.

Let \(\Gamma\) be a simple graph and let \(N\leq\Aut(\Gamma)\). The \emph{simple quotient} \(\Gamma_N\) of~\(\Gamma\) \emph{with respect to}~\(N\) is the simple graph whose vertices are the \(N\)-orbits on \(V(\Gamma)\), with two distinct \(N\)-orbits adjacent whenever some edge of \(\Gamma\) joins a vertex of one of these two \(N\)-orbits to a vertex of the other.  By looking at \(\Gamma_N\) we therefore lose the information of whether a vertex has any neighbors within its \(N\)-orbit. Moreover, we only know in which other \(N\)-orbits its neighbors are but not how many in each adjacent \(N\)-orbit.

To retain all this information we use the standard description of graphs when forming quotients, following \cite[Section~2.2]{KMP18}. We represent \(\Gamma\) as a quadruple \((V(\Gamma),D(\Gamma),\beg,\inv)\), where \(V(\Gamma)\) is the set of \emph{vertices}, \(D(\Gamma)\) is the set of \emph{darts}, \(\beg:D(\Gamma)\to V(\Gamma)\) assigns to each dart its \emph{initial vertex}, and \(\inv\) is an involution on \(D(\Gamma)\) that assigns to each dart~\(x\) its \emph{inverse dart}~\(x^{-1}\). An \emph{edge} is an orbit of \(\inv\) and is therefore of the form \(\{x, x^{-1}\}\) for some \(x \in D(\Gamma)\). It is a \emph{semiedge} if \(x=x^{-1}\), a \emph{loop} if \(x\ne x^{-1}\) and \(\beg(x)=\beg(x^{-1})\), and a \emph{link} if \(x\ne x^{-1}\) and \(\beg(x)\ne\beg(x^{-1})\).  The \emph{endvertices} of an edge containing~\(x\) are \(\beg(x)\) and \(\beg(x^{-1})\). Two links are \emph{parallel} if they have the same endvertices.

The \emph{quotient} \(\Gamma/N\) of \(\Gamma\) \emph{with respect to}~\(N\) is the quadruple  
\[\bigl(V(\Gamma)/N,D(\Gamma)/N,\beg_N,\inv_N\bigr),\]
where \(V(\Gamma)/N\) and \(D(\Gamma)/N\) are the sets of the \(N\)-orbits on \(V(\Gamma)\) and \(D(\Gamma)\), respectively, and 
\[\beg_N(x^N)=\beg(x)^N\qquad\text{and}\qquad\inv_N(x^N)=(x^{-1})^N.\]
Thus, \(\Gamma/N\), unlike \(\Gamma_N\), may contain semiedges, loops and parallel links.

Let \(G\leq\Aut(\Gamma)\) be vertex-transitive. 
If \(N\lhd G\), then \(\Gamma/N\) is called a \emph{normal quotient}. Observe that the action of \(G\) on \(V(\Gamma)\) and \(D(\Gamma)\) induces an action of \(G/N\) on \(\Gamma/N\), which need not be faithful. If \(K\) denotes the kernel of the action of \(G\) on the set of \(N\)-orbits on \(V(\Gamma)\), then \(K/N\) is the kernel of the induced action of \(G/N\) on \(V(\Gamma/N)\), and \(G/K\) is the faithful permutation group induced by the action of~\(G\) on the set \(V(\Gamma)/N\). The natural map \(q_N:\Gamma\to\Gamma/N\), sending each vertex and dart to its \(N\)-orbit, is called the \emph{quotient projection}. Note that \(q_N\) is a covering projection if and only if \(N\) is semiregular on \(V(\Gamma)\) \cite[Lemma~2.1]{KMP18}. In this case we call \(\Gamma\) a \emph{normal \(N\)-cover} of \(\Gamma/N\).
\\

For \(r\geq3\), let \(C_r^{(2)}\) denote the doubled cycle obtained from \(C_r\) by replacing every edge by two parallel links, let \(C_r^o\) denote the graph obtained from \(C_r\) by attaching a loop at every vertex, and let \(C_r'\) denote the graph obtained from \(C_r\) by attaching a semiedge at every vertex. 
\\

The next proposition gives a classification of possible quotients of connected tetravalent half-edge-transitive graphs of odd order.

\begin{proposition}\label{prop:normal-quotients}
Let \(\Gamma\) be a connected tetravalent \(G\)-half-edge-transitive graph of odd order for some \(G \le \Aut(\Gamma)\). Let \(N\lhd G\) be intransitive on \(V(\Gamma)\), let \(r\) be the number of \(N\)-orbits on \(V(\Gamma)\), and let \(K\) be the kernel of the action of \(G\) on the set of \(N\)-orbits. Then \(r\geq3\) is odd and one of the following holds:
\begin{enumerate}
    \item[(i)] \(\Gamma/N\cong C_r^o\), the cycle with a loop
    attached at every vertex;
    \item[(ii)] \(\Gamma/N\cong C_r'\), the cycle with a semiedge
    attached at every vertex;
    \item[(iii)] \(\Gamma/N\cong C_r^{(2)}\), the doubled cycle;
    \item[(iv)] \(r \ge 5\), \(\Gamma/N\) is a tetravalent simple graph, \(K=N\), \(N\) is
    semiregular on \(V(\Gamma)\), and \(\Gamma\) is a normal
    \(N\)-cover of \(\Gamma/N\). Moreover, \(\Gamma/N\) is \(G/N\)-half-edge-transitive.
\end{enumerate}
In cases (i), (ii) and (iii), \(K/N \) is a \(2\)-group and \(G/K \cong D_r\). In particular, \(G/N\) is solvable. 
\end{proposition}

\begin{proof}
Let \(E_1\) and \(E_2\) be the two \(G\)-orbits on \(E(\Gamma)\) and set \(\Gamma_i=(V(\Gamma),E_i)\) for \(i\in\{1,2\}\). Since \(G\) has exactly two orbits on arcs, \(\Gamma_i\) is \(G\)-arc-transitive and thus regular, say of valence \(d_i\). Since \(|V(\Gamma)|\) is odd, both \(d_1\) and \(d_2\) are even. Applying \(d_1+d_2=4\) we thus have \(d_1=d_2=2\).

Let \(\mathcal B\) be the set of \(N\)-orbits on \(V(\Gamma)\). Since \(N\lhd G\) and \(G\) is vertex-transitive, \(\mathcal{B}\) is an imprimitivity block system (unless \(N=1\)). For each \(B\in\mathcal B\), we thus have that \(|V(\Gamma)|=r|B|\), and hence both \(r\) and \(|B|\) are odd. Since \(N\) is intransitive, this forces \(r\geq3\).

Fix \(i\in\{1,2\}\). Since \(G\) is transitive on \(E_i\), either every edge of \(E_i\) has both endvertices in the same \(N\)-orbit, or the endvertices of each edge of \(E_i\) are in two distinct \(N\)-orbits (we will say that the edge-orbit \(E_i\) is \emph{internal} or \emph{external}, respectively).

Suppose first that \(E_i\) is external. Let \(\Delta_i\) be the simple graph on \(\mathcal B\) in which two distinct \(N\)-orbits are adjacent whenever they are joined by an edge of \(E_i\). Since the vertices of \(\Delta_i\) are \(N\)-orbits and \(G\) induces a transitive subgroup of \(\Aut(\Delta_i)\), the fact that \(d_i=2\) and that \(\Delta_i\) is of odd order implies that \(\Delta_i\) is 2-regular. Moreover, every vertex in an \(N\)-orbit \(B\) has exactly one \(E_i\)-neighbor in each of the two \(N\)-orbits adjacent to \(B\) in \(\Delta_i\).

Suppose now that \(E_i\) is internal. Since \(N\) is transitive on each \(B \in \mathcal{B}\) and \(d_i=2\), we get that the induced subgraph \(\Gamma_i[B]\) of~\(\Gamma_i\) on~\(B\) is a disjoint union of~\(m\) copies of the~\(s\)-cycle \(C_s\) for some odd integers \(m\) and \(s\).
Let \(C\) be a connected component of \(\Gamma_i[B]\) and pick \(v \in C\). The setwise stabilizer \(N_C\) is transitive on \(C\), and hence the restriction~\(N_C^C\) of~\(N_C\) to~\(C\) is a transitive subgroup of \(\Aut(C)\cong D_{s}\). It follows that \(N_C^C\cong \ZZ_s\) or \(D_{s}\) (since \(s\) is odd). In the former case the two darts corresponding to the edges of \(E_i\) and where the initial vertex is~\(v\), belong to distinct \(N\)-orbits and give rise to a loop in \(\Gamma/N\). In the latter case these two darts belong to the same \(N\)-orbit and therefore give rise to a semiedge in \(\Gamma/N\).

Since \(\Gamma\) is connected and \(r \ge 3\), the two edge-orbits \(E_1, E_2\) cannot both be internal. We therefore have two possibilities.
Suppose first that exactly one of them, say \(E_1\), is internal. Then \(\Delta_2\) contains all links between distinct \(N\)-orbits. Since \(\Gamma/N\) is connected, \(\Delta_2\) is connected, and so \(\Delta_2\cong C_r\). By the previous paragraph we obtain \(\Gamma/N\cong C_r^o\) or \(\Gamma/N\cong C_r'\), respectively. This gives (i) and (ii).

Suppose next that both \(E_1\) and \(E_2\) are external. Since for \(i \in \{1,2\}\), \(\Delta_i\) is \(G/K\)-arc-transitive, it is clear that either \(E(\Delta_1)=E(\Delta_2)\), or \(E(\Delta_1)\cap E(\Delta_2)=\emptyset\). In the former case, connectedness of \(\Gamma/N\) implies that for \(i \in \{1,2\}\), \(\Delta_i \cong C_r\). Consequently, between any two adjacent \(N\)-orbits we get one link arising from \(E_1\) and one arising from \(E_2\) and these two links are distinct. Therefore every edge of the common cycle~\(C_r\) corresponds to two parallel links, and so \(\Gamma/N\cong C_r^{(2)}\), giving (iii).

It remains to consider the case where \(E(\Delta_1)\cap E(\Delta_2)=\emptyset\). Since \(\Delta_1\) and \(\Delta_2\) are \(2\)-regular, their union \(\Gamma/N\) is a simple tetravalent graph, and so we can identify \(\Gamma/N\) with the simple quotient~\(\Gamma_N\) of~\(\Gamma\) with respect to~\(N\). In particular, \(r\geq5\).
We show that in this case \(K=N\). Fix \(v\in V(\Gamma)\). By the above, the four neighbors of \(v\) lie in four distinct \(N\)-orbits, one in each. Let \(k\in K_v\). Since \(k\) fixes every \(N\)-orbit setwise, it fixes each of the four neighbors of \(v\). Repeating the argument and using connectedness of \(\Gamma\) we obtain \(k=1\) and hence \(K_v=1\). Since \(N \le K\), it follows that \(K=NK_v=N\). Moreover, since~\(N\) is semiregular on~\(V(\Gamma)\), \(\Gamma\) is a normal \(N\)-cover of \(\Gamma/N\). Since for each \(i \in \{1,2\}\), \(E_i\) is a single \(G\)-orbit on edges and on arcs, it gives rise to a single \(G/N\)-orbit on edges and on arcs. Thus, \(\Gamma/N\) is \(G/N\)-half-edge-transitive. This gives (iv).

It remains to establish the final assertion for cases (i)--(iii). To show that \(K/N\) is a \(2\)-group, pick \(v\in V(\Gamma)\). Since \(d_1=d_2=2\), \(G_v\) is a \(2\)-group and therefore \(K_v\) is a \(2\)-group. Moreover, since \(v^N=v^K\), we have that \(K=NK_v\), and so \(K/N= NK_v/N \cong K_v/(K_v\cap N)\) shows that \(K/N\) is a \(2\)-group as well.

Finally, in each of (i)--(iii), the links of \(\Gamma/N\) determine an underlying simple cycle \(C_r\). Since the action of \(G/K\) on this cycle is arc-transitive and faithful, it follows that \(G/K\cong\Aut(C_r)\cong D_r\). Therefore, since \( (G/N)/(K/N)\cong G/K\) and \(K/N\) are both solvable, \(G/N\) is also solvable.
\end{proof}

To complete the proof of Theorem~\ref{th:main}, we use the following two results. The first one follows from the proof of~\cite{FHKKM19} (but see also~\cite{YF21}) and it gives a sufficient condition for a quasi-semiregular element to project to the corresponding normal quotient. The second, from~\cite{YF21}, excludes the existence of quasi-semiregular elements in certain almost simple permutation groups.

\begin{proposition}\cite[Lemma 2.5]{FHKKM19} \label{prop:qsr-quotient}
Let \(\Gamma\) be a \(G\)-vertex-transitive graph for some \(G \le \Aut(\Gamma)\) and let \(g\in G\) be quasi-semiregular on \(V(\Gamma)\). Suppose that \(G\) contains a non-trivial normal subgroup \(M\) which is semiregular but not transitive on \(V(\Gamma)\). 
Then \(gM\neq M\) and \(gM\) is quasi-semiregular on \(V(\Gamma/M)\).
\end{proposition}

\begin{lemma}\cite[Lemma 3.2]{YF21} \label{lemma:almost-simple-qsr}
Let \(G\leq \Sym(\Omega)\) be an almost simple permutation group with socle \(T\). Suppose that \(T\) is transitive on \(\Omega\) and that \(G_\alpha\) is a \(2\)-group for some \(\alpha\in\Omega\). Then \(G\) contains no quasi-semiregular element.
\end{lemma}

We can now rule out the non-solvable case for half-edge-transitive graphs. More precisely, we obtain the following result.

\begin{proposition}\label{prop:nonsolvable}
Let \(\Gamma\) be a connected tetravalent half-edge-transitive graph admitting a quasi-semiregular automorphism. Then \(\Aut(\Gamma)\) is solvable.
\end{proposition}

The proof more or less follows the argument in the proof of \cite[Theorem~1.1]{YF21}, 
and so we only give its outline here. Suppose that \(A=\Aut(\Gamma)\) is non-solvable and choose~\(M\) to be maximal among its intransitive normal subgroups such that \(A/M\) is non-solvable. Since \(A/M\) is non-solvable, cases (i)--(iii)
of Proposition~\ref{prop:normal-quotients} are impossible. Hence \(M\) is semiregular and \(A/M\) acts faithfully on \(V(\Gamma/M)\). By Proposition~\ref{prop:qsr-quotient} (or directly if \(M=1\)), a quasi-semiregular involution of~\(A\) induces a quasi-semiregular involution in this quotient action, whose vertex stabilizers are \(2\)-groups by Lemma~\ref{lemma:aut} and the semiregularity of \(M\). 
The argument in~\cite{YF21} then considers a non-abelian simple direct factor of a minimal normal subgroup of \(A/M\) and its orbit containing the fixed vertex of the quasi-semiregular involution. This leads to a faithful almost simple permutation group with transitive socle and \(2\)-group point stabilizers, containing a quasi-semiregular involution, contrary to Lemma~\ref{lemma:almost-simple-qsr}. The group-theoretic part of that argument does not require arc-transitivity, and therefore applies here without change. We refer to \cite{YF21} for details. \\

We are now ready to complete the proof of Theorem~\ref{th:main}. If \(\Gamma\) is arc-transitive, the result follows from~\cite{YF21}. Otherwise, Lemma~\ref{lemma:aut} shows that \(\Gamma\) is half-edge-transitive. By Proposition~\ref{prop:nonsolvable}, \(\Aut(\Gamma)\) is solvable and hence Proposition~\ref{prop:solvable} implies that \(\Gamma\) is a Cayley graph of an abelian group of odd order.

\section{Distance magic graphs} \label{sec:DM}

We now turn to distance magic graphs. As already mentioned, in the case of regular graphs, we can work with an alternative definition of distance magic graphs and labelings, introduced in~\cite{MS21} and subsequently used in \cite{KRS26,RS24,RS25}. For a positive integer~\(n\), let \[\mathcal I_n=\{1-n,3-n,\ldots,n-3,n-1\}\] be the set of every other integer from \(1-n\) to \(n-1\). For a regular graph~\(\Gamma\) of order~\(n\), a \emph{distance magic labeling} of \(\Gamma\) is a bijection \(\ell\colon V(\Gamma)\longrightarrow \mathcal I_n \) such that \(\sum_{u\in\Gamma(v)}\ell(u)=0 \) for every \(v\in V(\Gamma).\)

Let \(A(\Gamma)\) denote the adjacency matrix of a graph~\(\Gamma\). The \emph{spectrum} of~\(\Gamma\) is the multiset of eigenvalues of \(A(\Gamma)\) (with their multiplicities). A graph is \emph{singular} if its adjacency matrix is singular, or equivalently, if \(0\) is an eigenvalue of~\(\Gamma\).

The following lemma and its consequence have been successfully used several times before and will also be very useful for us.

\begin{lemma}\cite[Lemma~2.1]{MS21}\label{lemma:zero}
Let \(\Gamma\) be a regular graph of even valency and order~\(n\). Then \(\Gamma\) is distance magic if and only if~\(0\) is an eigenvalue of~\(\Gamma\) and there exists a corresponding eigenvector whose entries are precisely the integers from~\(\mathcal{I}_n\) (in some order).
In particular, every distance magic graph of even valency is singular and its \(0\)-eigenspace contains a vector with pairwise distinct entries.
\end{lemma}

\begin{corollary}\cite[Corollary~3.2]{RS25}
\label{cor:kernel-collision}
Let \(\Gamma\) be a regular singular graph of even valency and order~\(n\). Let \(\mathcal B\) be a basis of the \(0\)-eigenspace. If there exist integers \(i,j\) with \(1\le i<j\le n\) such that the \(i\)-th coordinate of~\(b\) is equal to the \(j\)-th coordinate of~\(b\) for all \(b\in\mathcal B\), then \(\Gamma\) is not distance magic.
\end{corollary}

In the case of Cayley graphs of abelian groups, the question of whether a desirable eigenvector for the eigenvalue \(0\) exists has been successfully approached using the theory of irreducible group characters, see for instance~\cite{FMMR23,MS21,Rozman26, RS24}. Here, we review some definitions and results important for our paper.

Let \(n_1, n_2, \ldots, n_r\) be positive integers and let \(A\cong \mathbb Z_{n_1}\times\mathbb Z_{n_2}\times\cdots\times \mathbb Z_{n_r}\) be an abelian group (with additive operation). An \emph{irreducible character} of \(A\) is a homomorphism \(\chi\colon A\longrightarrow \mathbb{C}^{\times}.\)  By~\cite{AB95}, the group of all irreducible characters of \(A\) consists of the \(|A|\) homomorphisms \(\chi_{\boldsymbol{a}}\colon A\longrightarrow \mathbb{C}^{\times}\), for \(\boldsymbol a\in A\), defined by
\begin{equation}\label{eq:characters}
    \chi_{\boldsymbol a}(\mathbf x) = \prod_{j=1}^{r} e^{\frac{2\pi i a_jx_j}{n_j}},
\end{equation}
where \( \boldsymbol a=(a_1,\ldots,a_r)\in A, \mathbf x=(x_1,\ldots,x_r)\in A.\) In particular, distinct elements \(\boldsymbol a\in A\) give distinct irreducible characters of \(A\).

Moreover, by~\cite{Godsil93}, letting \(\Gamma=\Cay(A;S),\) where \(0\notin S\), and \(S=-S\), a complete set of eigenvalues of~\(\Gamma\) is
\begin{equation}\label{eq:spectrum}
Spec(\Gamma)
=\{\chi_{\boldsymbol a}(S)\colon \boldsymbol a\in A\},
\quad \text{where} \quad
\chi_{\boldsymbol a}(S)
=\sum_{s\in S}\chi_{\boldsymbol a}(s).
\end{equation}
In addition, if the elements of \(A\) are ordered as \(\mathbf x_1,\mathbf x_2,\ldots,\mathbf x_n\), then 
\begin{equation}\label{eq:character-eigenvector}
    \mathbf w_{\boldsymbol a}=
       \bigl(
          \chi_{\boldsymbol{a}}(\mathbf x_1),
          \chi_{\boldsymbol{a}}(\mathbf x_2),
          \ldots,
          \chi_{\boldsymbol{a}}(\mathbf x_n)
       \bigr)
\end{equation}
is an eigenvector of~\(\Gamma\) corresponding to the eigenvalue~\(\chi_{\boldsymbol{a}}(S)\). The vectors \(\mathbf w_{\boldsymbol {a}}\), \(\boldsymbol{a}\in A\), form a basis of \(\mathbb C^n\), so for every eigenvalue~\(\lambda\) of~\(\Gamma\), the corresponding eigenspace consists of all linear combinations of vectors \( \mathbf w_{\boldsymbol{a}}\), \(\chi_{\boldsymbol{a}}(S)=\lambda.\) In particular, the set \( \left\{\mathbf w_{\boldsymbol{a}} : \chi_{\boldsymbol{a}}(S)=0 \right\}\) forms a basis of the \(0\)-eigenspace of~\(\Gamma\). Observe that by Lemma~\ref{lemma:zero}, if \(\Gamma\) is distance magic, then there exists \(\boldsymbol{a} \in A\) such that \(\chi_{\boldsymbol{a}}(S) = 0\). \\

Nonsingularity of circulant graphs of prime-power order \(p^k\) whose valence is not divisible by~\(p\) was established in~\cite[Corollary~1.7]{LR13}. We extend this result to arbitrary vertex-transitive graphs.

\begin{proposition}\label{prop:prime}
Let \(p\) be a prime and let \(\Gamma\) be a vertex-transitive graph of order~\(p^k\), where \(k\geq1\). If the valence of~\(\Gamma\) is not divisible by~\(p\), then \(\Gamma\) is nonsingular and consequently not distance magic.
\end{proposition}

\begin{proof}
Let \(n=p^k\) be the order of~\(\Gamma\) and identify \(V(\Gamma)\) with \(\{0,1,\ldots,n-1\}\). Let \(P\) be a Sylow \(p\)-subgroup of~\(\Aut(\Gamma)\). It is well known (but see \cite[Theorem 3.4]{Wielandt64}) that since \(\Aut(\Gamma)\) is transitive on \(V(\Gamma)\), \(P\) is also transitive on \(V(\Gamma)\). Let \(A=(A_{i,j})\) be the adjacency matrix of~\(\Gamma\) and let \(a_j=A_{0,j}\) for \(j \in V(\Gamma)\). We claim that \(\modulo{\det A}{a_0+a_1+\cdots+a_{n-1}}{p}\).
By the Leibniz formula,
\begin{equation*}
\det A=\sum_{\sigma\in S_n}\bigl(\sgn(\sigma)\prod_{i=0}^{n-1}A_{i,i^\sigma}\bigr),
\end{equation*}
where \(S_n\) is the symmetric group of all permutations of \(V(\Gamma)\).

Consider the action of~\(P\) on~\(S_n\) by conjugation. Each permutation \(\sigma\in S_n\) contributes a product of~\(n\) entries of~\(A\) (one from each row and each column) together with its sign to the determinant. Observe that for each \(g\in P\le\Aut(\Gamma)\) we have \(A_{i,i^{\sigma^g}} = A_{i,i^{g^{-1}\sigma g}}=A_{i^{g^{-1}},i^{g^{-1}\sigma}}\). Therefore, since conjugation preserves signs, \(\sigma^g\) makes the same contribution to the determinant as~\(\sigma\). Consequently, any two permutations in the same \(P\)-orbit on~\(S_n\) make the same contribution to the determinant \(\det A\).

Since \(P\) is a \(p\)-group, each of its orbits on \(S_n\) has size a power of~\(p\). The contribution of each orbit of size greater than~\(1\) is therefore divisible by~\(p\). Furthermore, the \(P\)-orbit of~\(\sigma\) has size~\(1\) if and only if \(\sigma^g=\sigma\) for all \(g\in P\). Thus, these are precisely the elements of the centralizer \(C=C_{S_n}(P)\).
Since \(P\) is transitive on \(V(\Gamma)\), \(C\) is semiregular on \(V(\Gamma)\), so \(|C|\) divides \(n=p^k\). Consequently, \(C\) is a \(p\)-group, and hence for each \(\sigma\in C\), \(\modulo{\sgn(\sigma)}{1}{p}\). 
Moreover, transitivity of~\(P\) and the fact that \(\sigma\in C\) imply that \(A_{i,i^\sigma}=A_{0,0^\sigma}\) for all \(i\in \{0,1,\ldots,n-1\}\). Thus, since \(C\) is semiregular and \(A\) is a \(\{0,1\}\)-matrix, it follows that
\begin{equation}\label{eq:prime-power}
\modulo{\det A}{
\sum_{\sigma\in C}(A_{0,0^\sigma})^n
=\sum_{\sigma\in C}A_{0,0^\sigma}
=\sum_{i\in 0^C}a_i}
{p}.
\end{equation}

The sum on the right-hand side of~\eqref{eq:prime-power} differs from the sum in our claim by \(S=\sum_{i\notin 0^C}a_i\). What remains is thus to show that \(\modulo{S}{0}{p}\). To see this, consider the action of~\(P_0\) on \(V(\Gamma)\). Observe that the fixed points of~\(P_0\) are precisely the vertices in~\(0^C\). Indeed, since \(C\) centralizes~\(P\), each vertex in~\(0^C\) is fixed by~\(P_0\). Conversely, if \(i \in V(\Gamma)\) is fixed by~\(P_0\), the mapping \(\sigma :V(\Gamma) \to V(\Gamma)\) defined by \((0^g)^\sigma= i^g\), where \(g\in P\), is a well-defined permutation on~\(V(\Gamma)\) (recall that~\(P\) is transitive on this set). Moreover, since for each \(g,h \in P\) we have that 
\((0^g)^{h\sigma}=(0^{gh})^\sigma=i^{gh}=(i^g)^h=(0^g)^{\sigma h}\),
it follows that \(\sigma \in C\) and hence \(i\in 0^C\). 

Apart from the fixed points of~\(P_0\) on~\(V(\Gamma)\), all \(P_0\)-orbits are of sizes that are positive powers of~\(p\). Since also for each \(g\in P_0\le\Aut(\Gamma)\) we have \(A_{0,i} = A_{0^g,i^g}=A_{0,i^g}\), it follows that any two vertices in the same \(P_0\)-orbit on~\(V(\Gamma)\) give the same contribution to~\(S\). Consequently, the contribution of each \(P_0\)-orbit of size greater than~\(1\) to~\(S\) is divisible by~\(p\). Therefore, \(\modulo{S}{0}{p}\), which finally proves the claim.

Since the valence of~\(\Gamma\) (which is precisely \(a_0+a_1+\cdots+a_{n-1}\)) is not divisible by~\(p\), we have \(\det A\ne0\). Thus, \(\Gamma\) is nonsingular. That \(\Gamma\) is not distance magic now follows from Lemma~\ref{lemma:zero} and the well known fact that there are no distance magic graphs of odd valence.
\end{proof}

Before stating the next proposition, we observe one more thing. Let \(\Gamma\) be a connected tetravalent Cayley graph of odd order on an abelian group \(G\) with connection set~\(S \subseteq G\setminus\{0\}\). Since~\(|G|\) is odd, we have that \(s \ne -s\) for all~\(s \in G \setminus\{0\}\), and so \(S=\{\pm s_1,\pm s_2\}\). As~\(\Gamma\) is connected, it follows that \(G=\mathbb{Z}_m\times\mathbb{Z}_n\) for some odd integers~\(m\) and~\(n\). Thus, it suffices to consider connection sets of the form \(\{\pm(x_1,y_1),\pm(x_2,y_2)\}\).

\begin{proposition} \label{prop:CayleyAbelian}
Let \(\Gamma\) be a connected tetravalent Cayley graph of an abelian group of odd order. Then \(\Gamma\) is not singular and is therefore not distance magic.
\end{proposition}

\begin{proof}
By the remarks preceding this proposition we can assume that \(\Gamma=\Cay(G;S)\), where \(G=\ZZ_m\times \ZZ_n\) for some odd~\(m\) and~\(n\) and \(S=\{\pm(x_1,y_1),\pm(x_2,y_2)\}\). Suppose that \(\Gamma\) is singular. Then, by~(\ref{eq:spectrum}) there exists \((a,b)\in G\) such that \(\chi_{(a,b)}(S) = 0\). Following~(\ref{eq:characters}) we have
\begin{equation} \label{eq:chi}
    \chi_{(a,b)}(S)=
    e^{\frac{2\pi i ax_1}{m}} e^{\frac{2\pi i by_1}{n}} +e^{\frac{2\pi i ax_2}{m}} e^{\frac{2\pi i by_2}{n}} +
    e^{-\frac{2\pi i ax_1}{m}} e^{-\frac{2\pi i by_1}{n}} +e^{-\frac{2\pi i ax_2}{m}} e^{-\frac{2\pi i by_2}{n}}. 
\end{equation}
Setting \(\theta_j=\frac{2\pi ax_j}{m}+\frac{2\pi by_j}{n}\) for \(j \in \{1,2\}\), (\ref{eq:chi}) gives \(2\cos\theta_1+2\cos\theta_2 = 0\), which is in turn equivalent to \(\theta_1 = \pi \pm \theta_2 + 2k\pi\) for some integer~\(k\). Thus, for~\(\Gamma\) to be singular,
\[2(anx_1 + bmy_1) = mn \pm 2(anx_2 + bmy_2 + mnk),\] 
must hold for some integer~\(k\), which implies that at least one of \(m\) and \(n\) is even, a contradiction. Therefore, for all \((a,b)\in G\), \(\chi_{(a,b)}(S)\neq0\), so \(\Gamma\) is not singular and hence by Lemma~\ref{lemma:zero} also not distance magic.
\end{proof}

\section{An application to self-reverse distance magic labelings} \label{sec:applications}

We now explain in more detail how the results of the previous sections relate to the questions raised in~\cite{KRS26} concerning self-reverse distance magic labelings of tetravalent vertex-transitive graphs. 
Recall that for a regular graph \(\Gamma\) of order~\(n\), we use the set of labels \(\mathcal I_n=\{1-n,3-n,\ldots,n-1\}\) when searching for a distance magic labeling. Let \(\ell:V(\Gamma)\to\mathcal I_n\) be a distance magic labeling of~\(\Gamma\). For each \(v\in V(\Gamma)\), let~\(v^\ell\) denote the unique vertex such that \(\ell(v^\ell)=-\ell(v).\) The labeling \(\ell\) is called \emph{self-reverse} if the permutation \(v\mapsto v^\ell\) is an automorphism of \(\Gamma\). If~\(n\) is odd, this automorphism is an involution fixing precisely the vertex labeled zero, and is therefore quasi-semiregular. 

For clarity, we first restate all the relevant questions and problems from~\cite{KRS26}.

\begin{question}\cite[Question 7.1]{KRS26}\label{q:7.1}
Do there exist connected tetravalent vertex-transitive distance magic graphs of odd order? If so, does any of them admit a self-reverse distance magic labeling?
\end{question}

\begin{problem}\cite[Problem 7.3]{KRS26}\label{p:7.3}
Characterize connected tetravalent vertex-transitive distance magic graphs and determine which of them admit self-reverse distance magic labelings.
\end{problem}

\begin{question}\cite[Question 7.4]{KRS26}\label{q:7.4}
Does there exist a connected tetravalent vertex-transitive distance magic graph that admits no self-reverse distance magic labeling?    
\end{question}

To some extent, all questions concern graphs of odd order. By Lemma~\ref{lemma:zero}, every regular distance magic graph is singular. In particular, each tetravalent vertex-transitive distance magic graph (of odd order) must be singular. It thus seems reasonable to first ask if tetravalent vertex-transitive singular graphs of odd order actually exist. We are not aware of any systematic investigation of such graphs. The following example, identified with the assistance of AI, shows that such graphs do indeed exist. Let \(F\) denote the well-known Foster graph and let \(L(F)\) be its line graph. Since \(F\) is cubic and arc-transitive, its line graph \(L(F)\) is connected, tetravalent and vertex-transitive. Moreover, \(|V(L(F))|=|E(F)|=135,\) and hence \(L(F)\) has odd order. The Foster graph has \(-1\) as an eigenvalue, and therefore (see, for instance~\cite[Theorem~2.15]{CDS80}), \(0\) is an eigenvalue of its line graph. Thus, \(L(F)\) is singular. It turns out, however, that it doesn't have a \(0\)-eigenvector required by Lemma~\ref{lemma:zero} to be distance magic. Thus, it does not provide an answer to Question~\ref{q:7.1}.

We next describe the restrictions imposed by the results of the present paper. Suppose that~\(\Gamma\) is a connected tetravalent vertex-transitive distance magic graph of odd order. Then \(\Gamma\) cannot admit a quasi-semiregular automorphism. Indeed, if such an automorphism exists, Theorem~\ref{th:main} implies that \(\Gamma\) is a Cayley graph of an abelian group of odd order, which however contradicts Proposition~\ref{prop:CayleyAbelian}. We therefore obtain the following immediate consequence.

\begin{corollary} \label{cor:no-qsr-dm}
Let \(\Gamma\) be a connected tetravalent vertex-transitive distance magic graph of odd order. Then \(\Gamma\) admits no quasi-semiregular automorphism.
\end{corollary}

In particular, if a connected tetravalent vertex-transitive distance magic graph of odd order exists, then its structure is highly restricted. Proposition~\ref{prop:CayleyAbelian} (and also the fact, that each Cayley graph of an abelian group of odd order admits a quasi-semiregular involution, namely the one acting by inversion) shows that such a graph cannot be a Cayley graph of an abelian group. Thus, if it is a Cayley graph, its underlying group is non-abelian.
The possible order of such a graph can also be restricted further. By Proposition~\ref{prop:prime}, (since the valence is~\(4\)) the order of a connected tetravalent vertex-transitive distance magic graph of odd order cannot
be a power of a prime. Altogether, a hypothetical example must be a singular connected tetravalent vertex-transitive graph of odd order divisible by at least two distinct primes, which is either non-Cayley or a Cayley graph on a non-abelian group.

Although the line graph of the Foster graph is not distance magic, it provides an example of a singular connected tetravalent vertex-transitive non-Cayley graph of odd order. We now present an example of a singular connected tetravalent Cayley graph of odd order, also identified with the assistance of AI.
Let
\[G=\left\langle t,a,b,c\ \middle|\
\begin{gathered}
t^{15}=a^{15}=b^{15}=c^{15}=1, ab=ba,\ ac=ca,\ bc=cb,\\
t^{-1}at=b,\ t^{-1}bt=c,\ t^{-1}ct=a, (abc)^3=t^3
\end{gathered}
\right\rangle
\]
and let \(\Gamma=\Cay(G;S)\), where \(S=\{a,a^{-1},t,t^{-1}\}\). One can check (using a computer) that~\(G\) is non-abelian and has order \(10\,125\), and that \(\Gamma\) is connected, tetravalent and singular. However, we do not know whether it is distance magic or not, so it remains a possible candidate for a tetravalent vertex-transitive distance magic graph of odd order. Determining whether it is distance magic may therefore be of independent interest. \\

We finally turn to self-reverse distance magic labelings and present the progress on the above questions. Recall that, for a distance magic graph of odd order, the involutory automorphism swapping the vertices with opposite labels is quasi-semiregular. Corollary~\ref{cor:no-qsr-dm} therefore immediately yields Corollary~\ref{cor:self-reverse}. 
This corollary gives a partial answer to above mentioned questions. First, it answers the self-reverse part of Question~\ref{q:7.1}: if a connected tetravalent vertex-transitive distance magic graph of odd order exists, its distance magic labelings are not self-reverse. Thus, while the existence of such graphs remains open, the question of whether they admit self-reverse distance magic labelings is completely resolved. Moreover, Corollary~\ref{cor:self-reverse} gives a partial answer to Problem~\ref{p:7.3}: in the case of odd order, such a graph does not admit a self-reverse labeling.
Finally, Corollary~\ref{cor:self-reverse} is also relevant to Question~\ref{q:7.4}: it does not establish the existence of such a graph, but it shows that every connected tetravalent vertex-transitive distance magic graph of odd order, if one exists, necessarily has the required property. Consequently, any positive answer to the existence part of Question~\ref{q:7.1} would at the same time provide a positive answer to Question~\ref{q:7.4}.

\section*{Declarations and acknowledgements}

During the preparation of this work the authors used ChatGPT to identify the examples of singular tetravalent vertex-transitive graphs of odd order presented in Section~\ref{sec:applications}. After using this tool, the authors computationally verified these examples and take full responsibility for their accuracy. \\

\noindent
{\bf Competing interests:} The authors have no relevant competing interests to declare. \\

\noindent
{\bf Funding:} The authors acknowledge the financial support by the Slovenian Research and Innovation Agency (Young researchers program, research program P1-0285 and research project J1-70047).

\printbibliography

\end{document}